\documentclass{article}
\usepackage[margin=1.2in]{geometry}
\usepackage{amsmath,amssymb,amsthm}
\usepackage{xcolor}
\usepackage[hidelinks]{hyperref}

\newtheorem{theorem}{Theorem}[section]
\newtheorem{lemma}[theorem]{Lemma}
\DeclareMathOperator{\mb}{mb}
\DeclareMathOperator{\Var}{Var}
\newcommand{\E}{\mathbb E}

\title{An Asymptotic Bound for Weighted Bisections in Triangle-Free Subcubic Graphs}
\author{Will Hausmann\\
School of Mathematics, Georgia Institute of Technology}
\date{\today}

\begin{document}

\maketitle

\begin{abstract}
Let $G$ be a triangle-free subcubic graph on $n$ vertices with
nonnegative edge weights, and let $w(G)$ be its total edge weight.
We prove that $G$ has a bisection of weight at least
$(15/19-C/n)w(G)$ for an absolute constant $C$.
We start with a $2$-quasi-bisection and apply a randomized cut
construction. We then reduce the imbalance while preserving most of the expected cut weight.
\end{abstract}


\section{Introduction}

Let $G=(V,E,w)$ be a finite simple graph with edge weights
$w:E\to[0,\infty)$. For $F\subseteq E$, write
$w(F)=\sum_{e\in F}w(e)$ and $w(G)=w(E)$. The \emph{weighted degree}
of a vertex is the sum of the weights of its incident edges.
For disjoint sets $A,B\subseteq V$, let $E(A,B)$ be the set of edges
with one endpoint in $A$ and the other in $B$. A partition $(L,R)$ of
$V$ defines a cut of weight $w(E(L,R))$ and imbalance
$\bigl||L|-|R|\bigr|$. It is a \emph{bisection} if its imbalance is
at most one. Write $\operatorname{mc}(G,w)$ and $\mb(G,w)$ for the
maximum weight of a cut and a bisection, respectively. We take all edge
weights to be one in the unweighted case. A graph is \emph{cubic} if all
vertices have degree three and \emph{subcubic} if its maximum degree is
at most three.

Every subcubic graph has a cut of weight at least $\frac23 w(G)$. This bound is sharp for
the unit-weight $K_4$. For unweighted triangle-free graphs, Hopkins
and Staton~\cite{HopkinsStaton1982} proved the sharp $\frac45$ bound
for cubic graphs, and Bondy and Locke~\cite{BondyLocke1986} extended
it to subcubic graphs. Bondy and Locke identified the Petersen graph
and the dodecahedral graph as the only connected cubic equality
cases. Xu and Yu~\cite{XuYu2008} completed the characterization,
showing that exactly seven connected triangle-free subcubic graphs
attain equality. Zhu~\cite{Zhu2009} then obtained the stronger bound
of $\frac{17}{21}|E|$ for $2$-connected triangle-free subcubic graphs
outside those seven exceptions.

For weighted Max Cut in triangle-free subcubic graphs, Gutin and Yeo~\cite{GutinYeo2023} proved
$\operatorname{mc}(G,w)\ge \frac{8}{11}w(G)$ for subcubic graphs and
conjectured that the unweighted coefficient $\frac45$ also holds for
arbitrary nonnegative weights. Hausmann~\cite{Hausmann2026} improved
the general triangle-free bound to $\frac{15}{19}w(G)$.

For maximum bisections, Bollob\'as and Scott~\cite{BollobasScott2004}
proved the sharp lower bound $\frac23|E|$ for cubic graphs. 
Gerke, Gutin, Yeo, and Zhou~\cite{GerkeEtAlBoundedDegrees2024}
extended the sharp $\frac23$ bound to weighted subcubic graphs.
For triangle-free subcubic graphs, the unit-weight claw $K_{1,3}$
still attains $\frac23$, since every bisection cuts two of its three
edges. Excluding the claw, Gerke, Gutin, Yeo, and
Zhou~\cite{GerkeEtAlTriangleFree2026} proved a weighted bound of
$\frac{613}{855}$ and conjectured the sharp value $\frac{11}{15}$,
which they proved for bridgeless triangle-free cubic graphs.
Wu and Zeng~\cite{WuZeng2026} recently proved the full $\frac{11}{15}$ conjecture. The Petersen graph shows sharpness, since its maximum bisection has $11$ of its $15$ edges, while its maximum cut has $12$.

Our main result shows that for large triangle-free subcubic graphs,
the weighted bisection guarantee approaches the $\frac{15}{19}$ Max
Cut bound.

\begin{theorem}\label{thm:main}
There is an absolute constant $C$ such that every edge-weighted
triangle-free subcubic graph $G$ on $n\ge 1$ vertices satisfies
\[
\mb(G,w)\ge \left(\frac{15}{19}-\frac{C}{n}\right)w(G).
\]
\end{theorem}

Thus only finitely many
underlying graphs can have a weighted or unweighted maximum-bisection ratio close to $\frac{11}{15}$.

The structural starting point comes from Ban and
Linial~\cite{BanLinial2016}. A partition is external if every vertex
has at least as many neighbors across the cut as on its own side.
In a cubic graph, each side then induces a disjoint union of edges and isolated
vertices. An external bisection of a cubic graph is called a
\emph{$2$-bisection}. Ban and Linial conjectured that the Petersen
graph was the only bridgeless cubic graph without an external bisection.

Ban and Linial also conjectured that every cubic graph has an external
partition of imbalance at most two. Esperet, Mazzuoccolo, and Tarsi~\cite[Conjecture~10]{EsperetEtAl2017}
gave an equivalent formulation in terms of vertex colorings.
They say a partition $(L,R)$ a \emph{$2$-quasi-bisection} if its imbalance is at most two and every component of $G[L]$ and $G[R]$ has at most two vertices. Mamleev and Shapko proved the even-order subcubic case, and Hao, Luo, and M\'a\v{c}ajov\'a
proved the conjecture for arbitrary order.

\begin{theorem}[Mamleev and Shapko~\cite{MamleevShapko2026},
Hao, Luo, and M\'a\v{c}ajov\'a~\cite{HaoEtAl2026}]
\label{thm:quasi}
Every finite simple subcubic graph has a $2$-quasi-bisection.
\end{theorem}

An unweighted maximum cut in a subcubic graph also has induced
components of order at most two, a property used in the weighted
Max Cut proof of \cite{Hausmann2026}. Theorem~\ref{thm:quasi}
gives the same component structure together with an imbalance of
at most two, so we can balance the starting cut by moving at most
one vertex. We also use its components to construct random cuts
with large expected weight. Each vertex placement depends on only a
bounded number of independent input signs, and each input sign affects
only a bounded number of placements. This lets us modify the random cut
to have bounded expected imbalance without decreasing its expected weight.
Moving vertices of small weighted degree
then gives a bisection at an expected cost of $O(w(G)/n)$.

\section{Cut and Balance Construction}

Let $G$ be a triangle-free subcubic graph, and let $(L,R)$ be a
partition such that every component of $G[L]$ and $G[R]$ has
at most two vertices. Set
\[
M_L=E(G[L]),\qquad M_R=E(G[R]), \qquad M = M_L \cup M_R.
\]

We describe the new cut $(L',R')$ by assigning a \textit{vertex placement sign}
$X_v\in\{-1,1\}$ to each vertex $v$. We put $v$ in $L'$ if
$X_v=1$ and in $R'$ if $X_v=-1$. Thus an edge $uv$ crosses
the new cut exactly when $X_u\ne X_v$. We sample a family of independent \emph{input signs}, each taking
the values $1$ and $-1$ with probability $1/2$. Each vertex sign
$X_v$ is a function of these input signs. The same
input sign may be used to determine several vertex signs.

A placement of a component of $G[L]$ or $G[R]$ is
\emph{proper} if its endpoints receive opposite signs whenever
the component is an edge. A singleton can receive either sign.
Thus each component has two proper placements.

\begin{lemma}\label{lem:cut}
Let $(L,R)$ be a partition of $V(G)$ such that every component
of $G[L]$ and $G[R]$ has at most two vertices. There exists a random
cut of $G$ whose vertex placement signs $X_v$ are functions of input signs. In this cut, each edge of $M_R$ crosses
with probability one, each edge of $M_L$ crosses with probability
at least $7/8$, and each edge of $E(L,R)$ crosses with probability
at least $3/4$.

Negating all input signs negates every $X_v$.
Each vertex placement sign depends on at most five input signs,
and each input sign is used to determine at most ten vertex
placement signs.
\end{lemma}

\begin{proof}
We will construct the new partition by randomizing proper placements of components $G[R]$ and optimizing the placement of components of $G[L]$. For each component $C$ of $G[R]$, choose a vertex $u\in V(C)$
and sample an input sign $Z_C$. Set
$X_u=Z_C$. If $C$ is an edge $uv$, set $X_v=-Z_C$. This cuts every edge of $M_R$.

After assigning the vertex placement signs on $R$, consider a
component $D$ of $G[L]$. Choose a vertex $u\in V(D)$ and sample
an independent uniform input sign $Z_D$.

Suppose first that $D$ has neighbors in $k\le 3$ components
$C_1,\ldots,C_k$ of $G[R]$. We will use the vertex placement signs of $C_1,\ldots,C_k$ to determine the vertex placement sign $X_u$ and set $X_v = - X_u$ if $D = uv$.

For each $i$, the graph induced by $V(C_i)\cup V(D)$ is connected
and triangle-free on at most four vertices, so it is bipartite.
The placement signs on $C_i$ therefore determine a unique placement
of $D$ in which every edge of this induced graph crosses. Say that
$C_i$ \textit{prefers} the resulting choice of $X_u$.

Reversing the placement of $C_i$ reverses its preferred choice.
Since the placements of the $C_i$ are chosen independently and
uniformly, each $C_i$ prefers either choice of $X_u$ with probability
$1/2$. Choose the placement sign $X_u$ as follows.

\begin{itemize}
    \item If $k=0$, set $X_u=Z_D$. If $D$ is an edge $uv$, set $X_v=-X_u$.
    
    \item If $k=1$, choose the sign preferred by $C_1$.

\item If $k=2$, set $X_u$ to the common preferred placement sign
if $C_1$ and $C_2$ agree. If $C_1$ and $C_2$ disagree, set $X_u=Z_D$.
The two components agree with probability $1/2$. In case of
disagreement, each component gets its preferred sign with probability $1/2$.
Thus each gets its preferred sign with probability $3/4$.

\item If $k=3$, set $X_u$ to the placement sign preferred by at
least two components. A given component gets its preferred sign
unless both other components prefer the opposite sign. This happens with probability $1/4$, so each
component gets its preferred sign with probability $3/4$.
\end{itemize}

If $D$ is an edge component, the edge of $D$ always crosses. Every edge between $D$ and $C_i$ crosses whenever $X_u$ gets the preferred sign of $C_i$. Hence every edge between $D$ and $R$ crosses with probability at least $3/4$.

It remains to consider the case in which $D$ has neighbors in four
distinct components of $G[R]$. Since $G$ is subcubic, $D$ is an edge
$uv$, and each of $u$ and $v$ has two neighbors in $R$. Write
$u_1,u_2$ and $v_1,v_2$ for these neighbors, respectively. The vertex placement signs of $\{u_1,u_2,v_1,v_2\}$ are independent and uniform because they
lie in distinct components of $G[R]$.

Call an endpoint $u$ or $v$ \emph{rigid} if its two neighbors in $R$ have the same
placement sign, and \emph{flexible} otherwise. Give each rigid endpoint
the sign opposite to the common sign of its two neighbors. If exactly
one of $u$ or $v$ is flexible, give it the sign opposite to that of the rigid
endpoint. If both endpoints are flexible, use the independent uniform
input sign $Z_D$ to set $X_u=Z_D$ and $X_v=-Z_D$.

Each endpoint is rigid with probability $1/2$, in which case both of its
edges to $R$ cross. Conditional on $u$ being flexible, each of $uu_1$ and $uu_2$ crosses with
conditional probability $1/2$. The same argument applies to $v$.
Thus each of the four external edges crosses with probability
\[
\Pr(uu_i\text{ crosses}) = \Pr(vv_j\text{ crosses}) = \frac12+\frac12\cdot\frac12=\frac34.
\]

The edge $uv$ crosses whenever at least one endpoint is flexible.
The rigidity events are independent, so this occurs with probability
$3/4$. When both endpoints are rigid, their prescribed placement signs
are independent and uniform, so they are opposite with probability
$1/2$. Therefore
\[
\Pr(uv\text{ crosses})
=\frac34+\frac14\cdot\frac12
=\frac78.
\]

Writing $W_D$ for the total weight of the four external edges, the
expected crossing weight of these edges together with $uv$ is
\[
\frac34 W_D+\frac78 w(uv).
\]

Negating all input signs reverses the placement of each component of
$G[R]$, so every $C_i$ reverses its preference for $X_u$. For a
component $D$ with at most three neighboring components, this reverses
the common or majority choice for $X_u$. A tie remains a tie and is
resolved by the negated input sign $Z_D$. In the four-component case, the rigid endpoints stay rigid and their
prescribed signs reverse. A flexible endpoint is placed opposite the
rigid endpoint if there is one. If both endpoints are flexible,
their placement is reversed by negating $Z_D$.

Thus every vertex placement sign is negated.

Each vertex placement sign is determined by at most five input signs. For a vertex in $R$, only the input sign of its component is needed. For a vertex in a component $D$ of $G[L]$, its placement is determined
by the input signs of the at most four components of $G[R]$ adjacent to $D$, together with the input sign $Z_D$.

A component of $G[R]$ contains at most two
vertices and has at most four edges to $L$. Its input
sign is therefore used by at most two vertices in $R$
and at most eight vertices in $L$. The input sign of a
component of $G[L]$ is used only within that component.
\end{proof}

Now we show how to turn the random cut into
a bisection whose weight is within $O(w(G)/n)$ of the original
expected cut weight. We modify the random cut to have bounded expected imbalance while keeping its expected weight large. Then form a bisection by moving vertices of small weighted degree from its larger side. 

\begin{lemma}\label{lem:move}
Let $G$ be an edge-weighted graph on $n\ge 1$ vertices, and let
$(L,R)$ be a cut of imbalance $s$. Then $G$ has a bisection
$(L',R')$ satisfying
\[
w(E(L,R))-w(E(L',R'))
\le \left\lfloor \frac{s}{2}\right\rfloor
     \cdot \frac{2w(G)}{(n+s)/2}
\le \frac{2s}{n}w(G).
\]
\end{lemma}

\begin{proof}
Move the $\lfloor s/2\rfloor$ vertices of smallest weighted degree
from the larger side to the smaller side. The larger side
contains $(n+s)/2$ vertices, and the sum of the weighted degrees
on the larger side is at most $2w(G)$.

The resulting imbalance is $s-2\lfloor s/2\rfloor\le 1$.
The lost crossing weight is at most $\lfloor s/2\rfloor$ times the average weighted
degree on the larger side.
\end{proof}

\begin{lemma}\label{lem:balance}
Let $d$ be a positive integer and let $G$ be an edge-weighted
subcubic graph on $n\ge 1$ vertices. Suppose a random cut $(L,R)$ of $G$ is
specified by vertex placement signs $X_v$ that are functions of a
finite family $Z=(Z_i)_{i\in I}$ of independent uniform input signs.
Assume that negating all input signs negates every vertex placement sign, that each $X_v$ depends
on at most $d$ input signs, and that each input sign is used to
determine at most $d$ vertex placement signs. There is a constant
$C_d$ depending only on $d$ and a random bisection $(L',R')$
satisfying
\[
\E\bigl[w(E(L',R'))\bigr]
\ge \E\bigl[w(E(L,R))\bigr]-C_d\frac{w(G)}{n}.
\]
\end{lemma}

\begin{proof}
For each vertex $v$, fix $I_v$ such that
the input signs $(Z_i)_{i\in I_v}$ determine $X_v$. For each $i\in I$, let $B_i$ consist of $i$ and every index $j$
such that $i$ and $j$ belong to $I_v$ for some vertex $v$, or $i$ and $j$ belong to $I_u\cup I_v$ for some edge $uv$. At most $d$ vertices use $Z_i$. Together with their neighbors,
these vertices form a set of size at most $4d$. Any vertex uses at most $d$ input
signs, so $|B_i|\le 4d^2=:B$.
Each index in $B_i$ belongs to at most $B$ sets $B_j$,
so $B_i$ intersects at most $B^2$ sets $B_j$.

We use the following variance bound. Suppose each $Y_i$
depends only on the independent input signs indexed by $B_i$.
If $B_i\cap B_j=\varnothing$, then $Y_i$ and $Y_j$ are independent.
If $B_i\cap B_j\neq\varnothing$,
\[
2|\operatorname{Cov}(Y_i,Y_j)|
\le \Var(Y_i)+\Var(Y_j).
\]

Let $m_i=|\{j\in I:B_i\cap B_j\ne\varnothing\}|$, so $m_i\le B^2$. Expanding the variance and dropping the independent covariances gives

\begin{equation}\label{eq:variance-bound}
\begin{aligned}
\Var\Bigl(\sum_{i\in I}Y_i\Bigr)
&= \sum_{\substack{i,j\in I\\ B_i\cap B_j\ne\varnothing}}
   \operatorname{Cov}(Y_i,Y_j) \\
&\le \frac12
   \sum_{\substack{i,j\in I\\ B_i\cap B_j\ne\varnothing}}
   \bigl(\Var(Y_i)+\Var(Y_j)\bigr) \\
&= \frac12\left(
   \sum_{i\in I}m_i\Var(Y_i)+\sum_{j\in I}m_j\Var(Y_j)
   \right) \\
&= \sum_{i\in I}m_i\Var(Y_i)
 \le B^2\sum_{i\in I}\Var(Y_i).
\end{aligned}
\end{equation}

For input signs $Z$, let $(L,R)$ be the cut resulting from those input signs.
Its signed imbalance is
\(
D(Z)=\sum_{v\in V(G)}X_v(Z)=|L|-|R|.
\)
We write $D$ when the input assignment is clear. For each $i\in I$, fix the other input signs and write $D$ as a constant plus $b_iZ_i$. Thus changing $Z_i$ from $-1$ to $1$ changes the signed imbalance by $2b_i$. The coefficient $b_i$ may depend on the other input signs. Since at most $d$ vertex placement signs depend on $Z_i$, we have $|b_i|\le d$.

Let $Z'=(Z_i')_{i\in I}$ be an independent copy of the input signs $Z=(Z_i)_{i\in I}$, with the same index set $I$. Starting from $Z'$, replace $Z_i'$ by $Z_i$ for each $i\in I$ in a fixed order. At step $i$, the
change in $D$ is $(Z_i-Z_i')$ times $b_i$ evaluated at the current values of the other input signs. Evaluating $b_i$ at the current values of the other input signs
gives a coefficient with the same distribution as $b_i$. This coefficient is independent of $Z_i-Z_i'$. Therefore, the change in signed imbalance $D$ has variance
$2\E[b_i^2]$ at this step. Let $Y_i$ be the signed imbalance after step $i$ minus
the signed imbalance before step $i$. The intermediate
terms cancel so we have
\[
\sum_{i\in I}Y_i=D(Z)-D(Z').
\]
Each $Y_i$ depends only on the pairs $(Z_j,Z_j')$ with $j\in B_i$,
so \eqref{eq:variance-bound} applies. By independence
of $Z$ and $Z'$, \(
\sum_{i\in I}Y_i=D(Z)-D(Z')
\) has variance $2\Var(D)$. Applying \eqref{eq:variance-bound} and using $\Var(Y_i)=2\E[b_i^2]$
gives
\begin{equation}\label{eq:imbalance-variance}
\Var(D)
= \frac12\Var\Bigl(\sum_{i\in I}Y_i\Bigr)
\le B^2\sum_{i\in I}\E[b_i^2]
\le dB^2\sum_{i\in I}\E[|b_i|].
\end{equation}
The last inequality follows because $|b_i|\le d$.

If $\E[|b_i|]=0$ for every $i\in I$, then $D$ is constant.
Negating all input signs negates $D$, so the constant is zero. Thus the imbalance is zero and the original cut is already a bisection.

If not all $\E[|b_i|]=0$, start with $P=\varnothing$ and all indices available. While any
indices remain, choose a remaining index $i$ maximizing
$\E[|b_i|]$, add it to $P$, and remove every remaining index in $B_i$, including $i$, so $B_i\cap P=\{i\}$ for every $i\in P$. Each step removes at most $B$ indices $j$, all with
$\E[|b_j|]\le \E[|b_i|]$. Hence
\[
\sum_{i\in P}\E[|b_i|]\ge \frac{1}{B}\sum_{i\in I}\E[|b_i|].
\]

Sample the input signs indexed by $I\setminus P$. Hold
these signs fixed, then choose the signs indexed by $P$ to maximize the cut weight, and adjust them to reduce the imbalance. By the definition of $B_i$, each vertex term in the cut imbalance $D$ and each edge term in the cut weight
depends on at most one unsampled sign. Thus
\begin{equation}\label{eq:cut-expansions}
\begin{aligned}
D &= D_0+\sum_{i\in P}b_iZ_i,\\
w(E(L,R)) &= W_0+\sum_{i\in P}a_iZ_i,
\end{aligned}
\end{equation}
where $D_0$ and $W_0$ are the expected signed imbalance and cut weight, conditional on the sampled signs
$(Z_j)_{j\in I\setminus P}$. For each $i\in P$, both $a_i$ and
$b_i$ are determined by the sampled signs indexed by
$B_i\setminus\{i\}$.

Sample independent uniform signs $T_i$ for $i\in P$, independently of the original input signs. Set $Z_i^{(0)}$ to the sign of $a_i$ if $a_i\ne 0$ and to $T_i$ otherwise. The starting cut has weight $W_0+\sum_{i\in P}|a_i|$ and signed imbalance $D_0+\sum_{i\in P}b_iZ_i^{(0)}$.

Partition the indices with $b_iZ_i^{(0)}>0$ into two groups
$P_1^+,P_2^+$, and partition the indices with $b_iZ_i^{(0)}<0$
into two groups $P_1^-,P_2^-$. Indices with $b_i=0$ are left out.
Construct the two partitions separately. In each one, start
with two empty groups and add each index to the group whose
current sum of $|b_i|$ is smaller. Since each addition is at
most $d$, the two sums differ by at most $d$ throughout.

In each partition, label the group with the smaller sum of
$|a_i|$ as $P_1^+$ and $P_1^-$. Thus
\[
2\sum_{i\in P_1^+}|a_i|
\le \sum_{i\in P_1^+\cup P_2^+}|a_i|
\le \sum_{i\in P}|a_i|,
\qquad
2\sum_{i\in P_1^-}|a_i|
\le \sum_{i\in P_1^-\cup P_2^-}|a_i|
\le \sum_{i\in P}|a_i|.
\]
Negating $Z_i^{(0)}$ reduces the cut weight
by $2|a_i|$. Hence negating the signs indexed by any subset of $P_1^+$ or $P_1^-$ reduces the cut weight by at most $\sum_{i\in P}|a_i|$.

Starting from the initial cut, we form two sequences, one in
which the signed imbalance decreases and one in which it increases.

\begin{itemize}
    \item[(S1)] Negate the signs indexed by $P_1^+$ one at a time.
    Each negation decreases $D$ by $2|b_i|$.
    \item[(S2)] Start again from the initial cut and negate the signs
    indexed by $P_1^-$ one at a time. Each negation increases
    $D$ by $2|b_i|$.
\end{itemize}

In each sequence the loss from the initial cut weight
$W_0+\sum_{i\in P}|a_i|$ is at most $\sum_{i\in P}|a_i|$,
so every cut in (S1) and (S2) has weight at least $W_0$.

Form a sequence of cuts by following (S1) in reverse then (S2) in order, counting the initial cut only once. In the resulting
sequence, $D$ only increases in steps of at most $2d$. Select the cut with the smallest absolute imbalance.

Define
\[
D^- = D_0-\sum_{i\in P_1^-\cup P_2^-}|b_i|,
\qquad
D^+ = D_0+\sum_{i\in P_1^+\cup P_2^+}|b_i|.
\]
The initial signed imbalance is $D_0$ plus the total $|b_i|$
in $P_1^+ \cup P_2^+$ minus the total $|b_i|$ in $P_1^- \cup P_2^-$.
Since the two positive groups have sums of $|b_i|$ within $d$,
negating the signs in $P_1^+$ decreases the imbalance by at least
the positive total minus $d$. Thus the first imbalance in the
sequence is at most $D^-+d$. Similarly, the last imbalance is
at least $D^+-d$.

If the sequence reaches or crosses zero, some cut has absolute
imbalance at most $d$, since each step is at most $2d$. If all
imbalances are positive, the first cut is closest to zero. If
all are negative, the last cut is closest. In all cases, the
selected cut has absolute imbalance at most
\begin{equation}\label{eq:selected-cut-imbalance}
d+\max\{0,D^-,-D^+\}.
\end{equation}

Consider negating all input signs. In \eqref{eq:cut-expansions}, this both negates the sampled signs
that determine the coefficients and replaces each explicit $Z_i$ by $-Z_i$. Global negation preserves the cut weight, so $a_i$ changes to $-a_i$, giving $(-a_i)(-Z_i)=a_iZ_i$. It negates the signed imbalance, so the constant term $D_0$ changes to $-D_0$ and the coefficient $b_i$ stays the same. Since $D_0$, $a_i$, and $b_i$ depend only on the sampled signs outside $P$, these are also their changes when we negate just the sampled signs outside $P$. Along with the sampled signs outside $P$, negate the signs used to break ties. Then every $Z_i^{(0)}$ changes sign,
whether it was chosen from the sign of $a_i$ or by a tie-break. Since $b_i$ stays the same and $Z_i^{(0)}$ changes sign, the sets of indices with $b_iZ_i^{(0)}>0$ and $b_iZ_i^{(0)}<0$ exchange roles. After negation, the value of $D^+$ is
\[
-D_0+\sum_{i\in P_1^-\cup P_2^-}|b_i|=-D^-.
\] Thus $D^+$ and $-D^-$ have the same distribution, and
\[
\E[D^+]=\frac12\E[D^+-D^-]
=\frac12\sum_{i\in P}\E[|b_i|].
\]

Since $D^+$ counts positive contributions, write
\[
D^+-D_0=\sum_{i\in P}\max\{0,b_iZ_i^{(0)}\}.
\]
The term $\max\{0,b_iZ_i^{(0)}\}$ depends only on the sampled
signs indexed by $B_i\setminus\{i\}$ and the independent uniform sign used if $a_i=0$, so \eqref{eq:variance-bound} applies. We have $\Var\bigl(\max\{0,b_iZ_i^{(0)}\}\bigr)\le \E[b_i^2]$  so
\eqref{eq:variance-bound} gives
\[
\Var(D^+-D_0)
= \Var \big(\sum_{i\in P}\max\{0,b_iZ_i^{(0)}\} \big)
\le B^2\sum_{i\in P}\E[b_i^2]
\le dB^2\sum_{i\in P}\E[|b_i|]
=2dB^2\E[D^+].
\]
Since $D_0=\E[D\mid (Z_j)_{j\in I\setminus P}]$, the law of total
variance gives $\Var(D_0) \le \Var(D)$. The variance bound \eqref{eq:imbalance-variance} and the choice of $P$ give
\[
\begin{aligned}
 \Var(D_0) \le \Var(D)
\le dB^2\sum_{i\in I}\E[|b_i|] \le dB^3\sum_{i\in P}\E[|b_i|]
=2dB^3\E[D^+].
\end{aligned}
\]
Since $D^+=D_0+(D^+-D_0)$,
$\Var(D^+)\le 2\Var(D_0)+2\Var(D^+-D_0)$.  Thus combining the bounds on
$\Var(D_0)$ and $\Var(D^+-D_0)$ gives
\[
\Var(D^+)
\le 2\Var(D_0)+2\Var(D^+-D_0)
\le 4dB^2(B+1)\E[D^+].
\]

Since $D^-\le D^+$, at most one of $D^-$ and $-D^+$ is positive.
Thus
\[
\max\{0,D^-,-D^+\}=\max\{0,D^-\}+\max\{0,-D^+\}.
\]
Since $D^-$ and $-D^+$ have the same distribution,
$\max\{0,D^-\}$ and $\max\{0,-D^+\}$ have the same expectation. For $m>0$, the quantity $(y-m)^2/(4m)$ is nonnegative and is at least $-y$, since $(y-m)^2+4my=(y+m)^2\ge 0$. Thus $\max\{0,-y\}\le (y-m)^2/(4m)$. Applying this with $y=D^+$ and $m=\E[D^+]$ and
taking expectations gives
\[
\E[\max\{0,-D^+\}]\le \frac{\Var(D^+)}{4\E[D^+]}.
\]
By \eqref{eq:selected-cut-imbalance} and using the symmetry between $D^-$ and $-D^+$, we find that the expected absolute imbalance of the selected cut is at most
\[
 \E[d+\max\{0,D^-,-D^+\}] = d+2\E[\max\{0,-D^+\}]
\le d+\frac{\Var(D^+)}{2\E[D^+]}
\le d+2dB^2(B+1).
\]

Let $s$ be the absolute imbalance of the selected cut. We have
$\E[s]\le d+2dB^2(B+1)$, and the cut selected from the sequence has weight at least
$W_0$. By Lemma~\ref{lem:move}, we can turn it into a bisection
$(L',R')$ with a loss of at most $2s\,w(G)/n$. Taking expectations
and using $\E[W_0]=\E[w(E(L,R))]$ gives
\[
\begin{aligned}
\E[w(E(L',R'))]
&\ge \E[W_0]-\frac{2w(G)}{n}\E[s]\\
&\ge \E[w(E(L,R))]
   -2d\bigl(1+2B^2(B+1)\bigr)\frac{w(G)}{n}.
\end{aligned}
\]
Thus the lemma holds with $C_d=2d\bigl(1+2B^2(B+1)\bigr)$,
where $B=4d^2$.
\end{proof}

\section{Proof of the main theorem}

\begin{proof}[Proof of Theorem~\ref{thm:main}]
By Theorem~\ref{thm:quasi}, choose a $2$-quasi-bisection $(L,R)$
of $G$. The cut $(L,R)$ has weight $w(G) -w(M)$ and imbalance
at most two. Lemma~\ref{lem:move} therefore gives
\begin{equation}\label{eq:direct-bisection-bound}
\mb(G,w)\ge w(G)-w(M)-\frac{4w(G)}{n}.
\end{equation}

Apply Lemma~\ref{lem:cut} to $(L,R)$ to get a random cut where each edge of $M_R$
crosses with probability $1$, each edge of $M_L$ crosses with
probability at least $7/8$, and each edge between $L$ and $R$
crosses with probability at least $3/4$. Apply Lemma~\ref{lem:balance}
with $d=10$ to get a random bisection whose expected weight gives
\[
\mb(G,w)\ge w(M_R)+\frac78w(M_L)+\frac34\bigl(w(G)-w(M)\bigr)
   -\frac{C_{10}w(G)}{n}.
\]

Next apply Lemma~\ref{lem:cut} to $(R,L)$. Now each edge of $M_L$
crosses with probability $1$ and each edge of $M_R$ crosses with
probability at least $7/8$. Each edge between $L$ and $R$ still
crosses with probability at least $3/4$. Applying
Lemma~\ref{lem:balance} again with $d=10$ gives a random bisection
whose expected weight gives
\[
\mb(G,w)\ge w(M_L)+\frac78w(M_R)+\frac34\bigl(w(G)-w(M)\bigr)
   -\frac{C_{10}w(G)}{n}.
\]

Averaging the two bounds gives each of $w(M_L)$ and $w(M_R)$
coefficient $\frac{15}{16}$. Hence
\begin{equation}\label{eq:averaged-bisection-bound}
\begin{aligned}
\mb(G,w)
&\ge \frac{15}{16}w(M)+\frac34\bigl(w(G)-w(M)\bigr)
      -\frac{C_{10}w(G)}{n}\\
&= \frac34w(G)+\frac{3}{16}w(M)-\frac{C_{10}w(G)}{n}.
\end{aligned}
\end{equation}

Take $\frac{3}{19}$ times \eqref{eq:direct-bisection-bound}
and $\frac{16}{19}$ times \eqref{eq:averaged-bisection-bound}.
The coefficients of $w(M)$ cancel, giving
\[
\mb(G,w)\ge
\left(\frac{15}{19}-\frac{12+16C_{10}}{19n}\right)w(G).
\]
Thus the theorem holds with $C=(12+16C_{10})/19$.
\end{proof}

\section{Use of AI}
The main mathematical ideas were developed by the author.
ChatGPT-6 was used to simplify and improve Lemma~\ref{lem:balance}.
It also assisted with improving LaTeX formatting and checking the manuscript for potential mathematical errors.
The author reviewed and verified all AI-assisted material and takes full responsibility for the content of this paper.

\section{Acknowledgments}
The author was partially supported by the United States Department of Education Graduate Assistance in Areas of National Need (GAANN) Award \# P200A240169.

\bibliographystyle{plain}
\bibliography{references}

\end{document}